\documentclass[11pt]{article}
\usepackage[margin=1in]{geometry}
\usepackage{amsmath,amssymb,amsfonts,amsthm,mathtools}
\usepackage[T1]{fontenc}
\usepackage{lmodern}
\usepackage{microtype}
\usepackage{tikz}
\usetikzlibrary{braids}
\usepackage{graphicx}
\usepackage{float}
\usepackage{enumitem}
\usepackage{xcolor}
\usepackage{hyperref}
\allowdisplaybreaks

\hypersetup{colorlinks=true,linkcolor=blue,citecolor=blue,urlcolor=blue}

\newtheorem{definition}{Definition}[section]
\newtheorem{remark}[definition]{Remark}

\newtheorem{proposition}[definition]{Proposition}
\newtheorem{theorem}[definition]{Theorem}

\newtheorem{example}[definition]{Example}

\newcommand{\Bn}{B_n}
\newcommand{\HH}{\mathcal H_n}
\newcommand{\GG}{\mathcal G_n}
\newcommand{\AAA}{\mathcal A}
\newcommand{\Id}{I}

\title{A Strand-Tracking Representation for the Braid Group}
\author{Arash Pourkia,\\College of Engineering and Technology,\\ American University of the Middle East, Kuwait; \\arash.pourkia@aum.edu.kw}

\begin{document}
\maketitle

\begin{abstract}
We define a representation of the braid group $B_n$ by following each strand through the braid and recording its successive over- and under-crossings. For a strand labeled $x$ meeting a strand labeled $y$ in Artin position $i$, we use the invertible three-index coefficients $A_{i,xy}$ and $B_{i,xy}$ to record over- and under-crossings, respectively. We impose three exchange laws arising from the cubic braid relation and define the corresponding universal coefficient algebra $\mathcal H_n$. We then construct a tensor--permutation group $\mathcal G_n$ and prove that the assignment of the accumulated strand histories and the associated permutation defines a homomorphism $H:B_n\to\mathcal G_n$. We illustrate the construction on several classical braid words, including those whose closures give the Hopf link, trefoil, figure-eight knot, Whitehead link, and Borromean rings.
\end{abstract}



\section{Introduction}\label{sec:introduction}

Braid groups were introduced by Artin in the 1920s and developed further in his paper \emph{Theory of Braids} \cite{Artin1925,Artin1947}. The group $B_n$ has several equivalent descriptions, including the Artin presentation, isotopy classes of $n$-strand braids, the fundamental group of the unordered configuration space of $n$ points in the plane, and the mapping class group of the disk with $n$ punctures (with the boundary fixed pointwise) \cite{Birman1974,KasselTuraev2008}. By Alexander's theorem every oriented link can be represented as the closure of a braid, and Markov's theorem describes when such closures are equivalent.

Several classical braid representations arise in knot theory and mathematical physics. The Burau representation \cite{Burau1936} is closely related to the Alexander polynomial, while the Jones polynomial arises from braid representations and the Hecke algebra \cite{Jones1985}. Lawrence's homological construction \cite{Lawrence1990} led to the Lawrence--Krammer representation, whose faithfulness was proved by Krammer \cite{Krammer2002}. Braid representations also arise from solutions of the Yang--Baxter equation and play a role in the theory of non-Abelian anyons and topological quantum computation \cite{NayakEtAl2008}.

In our previous work \cite{Pourkia2022}, we obtained an $n$-dimensional family of representations by following the strands of a braid and assigning scalar weights to their crossings. That family contains the unreduced Burau representation as a special case. In the present work we follow the same strand-based approach, but attach invertible noncommutative coefficients
\[
A_{i,xy},\qquad B_{i,xy},
\]
to record the over- and under-crossings, respectively, of the strand labeled $x$ with the strand labeled $y$ in Artin position $i$. Along each strand we multiply the coefficients, or their inverses, in the order of the crossings. We combine the resulting words in a tensor, ordered according to the final positions of the strands.

From the cubic braid relation we obtain three exchange laws, which we impose on the generators of a universal associative algebra $\mathcal H_n$. Taking account of both the tensor and the permutation of the strands, we define a group $\mathcal G_n$ and prove in Theorem~\ref{thm:representation} that
\[
H:B_n\longrightarrow\mathcal G_n
\]
is a group homomorphism.

The use of noncommutative words allows the order of the crossing interactions to enter the representation, in addition to the Artin position and the labels of the strands.

In Sections~\ref{sec:preliminaries} and \ref{sec:literature} we give the conventions and discuss related work. We describe the strand-tracking rules in Section~\ref{sec:informal} and give the formal construction in Section~\ref{sec:formal}. Section~\ref{sec:examples} contains examples of the representation.

\section{Preliminaries and notation}\label{sec:preliminaries}

For $n\geq 2$, the braid group $B_n$ is generated by the Artin generators
\[
\sigma_1,\ldots,\sigma_{n-1}
\]
subject to
\begin{equation}\label{farcomm}
\sigma_i\sigma_j=\sigma_j\sigma_i\qquad (|i-j|\geq 2)
\end{equation}
and
\begin{equation}\label{braidcubic}
\sigma_i\sigma_{i+1}\sigma_i=\sigma_{i+1}\sigma_i\sigma_{i+1}
\qquad (1\leq i\leq n-2).
\end{equation}
The identity braid is denoted by $1_{B_n}$.  A braid word is a product of letters $\sigma_i^{\pm1}$.  Throughout this paper braid diagrams are read from top to bottom, and the crossings in a displayed braid word are read in the order in which they occur from top to bottom in our diagrams.

We write
\[
[n]=\{1,2,\ldots,n\}
\]
for the strand-label set and $S_n$ for the symmetric group on $[n]$.  For $1\leq i\leq n-1$, $P_i\in S_n$ denotes the elementary permutation exchanging $i$ and $i+1$.  If $P,Q\in S_n$, permutation composition is written with the convention
\[
(PQ)(r)=P(Q(r)).
\]
Each crossing interchanges two adjacent positions. We denote the permutation of a braid $\beta$ by $P_\beta$, with $P_\beta(r)$ equal to the label of the strand in bottom position $r$. Thus the bottom order is $(s_{P_\beta(1)},\ldots,s_{P_\beta(n)})$.  The distinction between \emph{positions} and \emph{strand labels} is essential below: the first index $i$ in $A_{i,xy}$ or $B_{i,xy}$ records the Artin position of a crossing, whereas $x$ and $y$ are the labels of the strands occupying those positions when the crossing occurs.

The symbol $I$ denotes the identity element of a coefficient algebra. The symbol $\mathrm{id}$ denotes the identity permutation in $S_n$. For a unital algebra $R$, we write $R^\times$ for its group of units. Tensor products are taken over $k$ unless stated otherwise. We use the term \emph{strand-tracking representation} for the homomorphism constructed in Section~\ref{sec:formal}, with target the group $\mathcal G_n$ of tensor--permutation data.

\section{Related literature}\label{sec:literature}

For local representations of braid groups we refer to Mikhalchishina \cite{Mikhalchishina2013}. Irreducibility has been studied for extensions of the Burau and Gassner representations \cite{NasserAbdulrahim2021}, representations of dimension $n+1$ \cite{Sysoeva2021}, the Egea--Galina family \cite{KahilAbdulrahim2022}, local representations \cite{ChreifDally2024}, and a composition factor of the Bardakov--Bellingeri representation \cite{Nasser2024Irreducibility}.

Gustafson et al.\ \cite{GustafsonEtAl2020} construct braid representations using iterated twisted tensor products of algebras. Hietarinta, Martin, and Rowell \cite{HietarintaMartinRowell2024} classify constant Yang--Baxter solutions on a three-dimensional local space subject to additive charge conservation. For the corresponding classification of charge-conserving loop braid representations, see \cite{MartinRowellTorzewska2025}.

For virtual and universal braid groups and their representations, see \cite{BardakovNasybullov2020,BardakovEtAl2022}. Sysoeva \cite{Sysoeva2024Welded} studies irreducible representations of welded braid groups. Extensions to the singular braid monoid are investigated in \cite{BardakovChbiliKozlovskaya2024,Nasser2026LocalExtensions}, the latter treating local and $\Phi$-type extensions.

Morier-Genoud, Ovsienko, and Veselov \cite{MorierGenoudEtAl2024} study faithfulness of specializations of the Burau representation of $B_3$ using $q$-rationals. Kosyak \cite{Kosyak2025} describes the Lawrence--Krammer representation as a quantization of the symmetric square of the Burau representation. Shpilrain \cite{Shpilrain2024KnotInvariants} computes Alexander polynomials via free-group automorphisms, while Maria and Queffelec \cite{MariaQueffelec2026} give a fast algorithm for the Hecke representation, with applications to HOMFLY--PT computations.

Our construction differs from the above in its use of a tensor of ordered, noncommutative strand histories with coefficients indexed by both the Artin position and the two strand labels, as explained in the next section.

\section{Informal construction: strand-tracking histories for braids}\label{sec:informal}

We first describe the construction at the level of strand histories and braid diagrams; the formal algebraic formulation is given in Section~\ref{sec:formal}.  For a braid $\beta$, we follow each strand $s_x$ from top to bottom and record its successive over- and under-crossing interactions.  These interactions are encoded by three-index symbols $A_{i,xy}$ and $B_{i,xy}$ in an associative unital algebra $\AAA$.  The ordered product accumulated along each strand records its interaction history, and the resulting strand histories are assembled into a tensor in $\AAA^{\otimes n}$.

\subsection{Three-index coefficients and strand-tracking rules}\label{sec:coefficients}
Let \(k\) be a field with \(\operatorname{char}(k)\neq 2\), and fix an integer \(n\geq 2\).  Set
\[
[n]=\{1,2,\ldots,n\}.
\]
Let \(\AAA\) be an associative unital \(k\)-algebra, not assumed commutative, with identity element \(\Id\).  Assume that \(\AAA\) contains invertible elements
\[
A_{i,xy},\qquad B_{i,xy}\in \AAA^\times,
\]
defined for every
\[
1\leq i\leq n-1,\qquad x,y\in[n],\qquad x\neq y.
\]
The ordered pair in the subscript is written as \(xy\).  For instance,
\[
B_{i,(i+1)i}
\]
means the element \(B_{i,xy}\) with \(x=i+1\) and \(y=i\).

The symbols $A_{i,xy}$ and $B_{i,xy}$ record the interaction between strands $s_x$ and $s_y$ at a positive or negative crossing.  The first index $i$ records the Artin position of the crossing, while the ordered pair $xy$ records the labels of the two participating strands; see Figure~\ref{fig:positive-negative-crossing}.

We read braid diagrams from top to bottom.  The top order of the strands is denoted by
\[
(s_1,s_2,\ldots,s_n),
\]
where \(s_x\) is the strand carrying label \(x\).  If a braid expression \(\beta\) has final bottom order
\[
(s_{x_1},s_{x_2},\ldots,s_{x_n}),
\]
then the final tensor value is written in this bottom order.

\subsection*{Positive crossing rule}

Suppose that, at some stage of a braid expression, the strands occupying positions \(i\) and \(i+1\) are $s_x$ and $s_y$, so that the current local order is
\[
(s_x,s_y).
\]

\begin{figure}[H]
\centering
\begin{tikzpicture}
\pic[
  braid/number of strands=2,
  braid/width=.9cm,
  braid/height=1.0cm
] {braid={s_1^{-1}}};
\node at (0.45,2.1) {$\sigma_i$};
\node at (0,1.7) {$s_x$};
\node at (.9,1.7) {$s_y$};
\node at (-.25,-0.35) {$s_y:B_{i,yx}$};
\node at (1.45,-0.35) {$s_x:A_{i,xy}$};
\end{tikzpicture}
\begin{tikzpicture}
\pic[
  braid/number of strands=2,
  braid/width=.9cm,
  braid/height=1.0cm
] {braid={s_1}};
\node at (0.45,2.1) {$\sigma_i^{-1}$};
\node at (0,1.7) {$s_x$};
\node at (.9,1.7) {$s_y$};
\node at (-.35,-0.35) {$s_y:A_{i,yx}^{-1}$};
\node at (1.35,-0.35) {$s_x:B_{i,xy}^{-1}$};
\begin{scope}[xshift=3.2cm]
\draw[thick] (0,1.6) -- (0,0);
\draw[thick] (.9,1.6) -- (.9,0);
\node at (0.45,2.1) {$1_{B_n}$};
\node at (0,1.7) {$s_x$};
\node at (.9,1.7) {$s_y$};
\node at (.45,-0.35) {$s_x:\Id \quad s_y:\Id$};
\end{scope}

\end{tikzpicture}

\caption{Tokens assigned to each strand in a positive crossing, a negative crossing, and no crossing.}
\label{fig:positive-negative-crossing}
\end{figure}
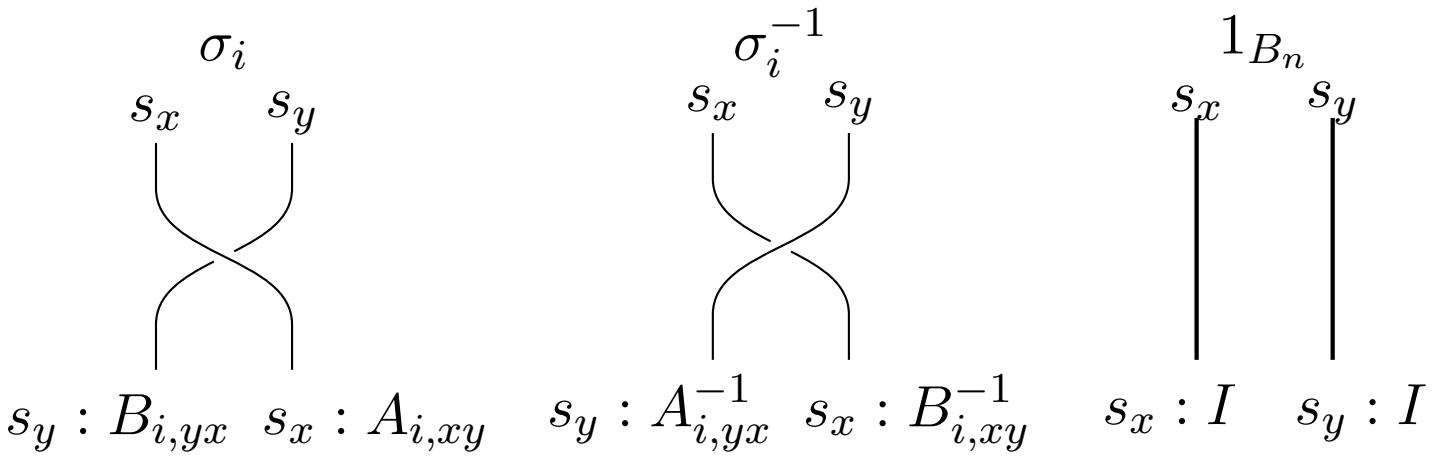

For a positive crossing \(\sigma_i\), the strand \(s_x\) passes over \(s_y\).  We assign the token $A_{i,xy}$ to $s_x$ and the token $B_{i,yx}$ to $s_y$ (see Figure~\ref{fig:positive-negative-crossing}):
\[
s_x:A_{i,xy},\qquad s_y:B_{i,yx}.
\]
After this crossing, the local order becomes
\[
(s_y,s_x).
\]

\subsection*{Negative crossing rule}

Suppose again that the current local order in positions \(i\) and \(i+1\) is
\[
(s_x,s_y).
\]
For a negative crossing \(\sigma_i^{-1}\), the strand \(s_y\) passes over the strand \(s_x\).  We assign (see Figure~\ref{fig:positive-negative-crossing})
\[
s_y:A_{i,yx}^{-1},\qquad s_x:B_{i,xy}^{-1}.
\]
After this crossing, the local bottom order becomes
\[
(s_y,s_x).
\]

\begin{remark}\label{rem:AB-meaning}
The letters \(A\) and \(B\) may be read as referring to ``Above'' and ``Below'', respectively.  Thus an \(A\)-token records that the corresponding strand passed above another strand, while a \(B\)-token records that the corresponding strand passed below another strand.
\end{remark}

\begin{remark}\label{rem:no-crossing}
If two strands do not cross, no nontrivial token is assigned to either strand; equivalently, each receives the identity token $I$ (see Figure~\ref{fig:positive-negative-crossing}).
\end{remark}

\subsection*{Accumulated tokens and tensor merge}

For a braid expression \(\beta\) in $B_n$, each strand \(s_x\) accumulates a token \(T_x(\beta)\in\AAA\) by multiplying, from top to bottom, the coefficients assigned to that strand as it passes through the braid diagram.  If a strand receives no nontrivial token, its accumulated token is \(\Id\).

If the bottom order of \(\beta\) is
\[
(s_{x_1},s_{x_2},\ldots,s_{x_n}),
\]
then the accumulated tensor of \(\beta\) is 
\begin{equation} \label{eq:tensor-merging}
H(\beta)=T_{x_1}(\beta)\otimes T_{x_2}(\beta)\otimes\cdots\otimes T_{x_n}(\beta).
\end{equation}

The tensor factors are ordered by the final bottom order of the strands, not by the original top order. In this section and in the examples of Section~\ref{sec:examples}, we use $H(\beta)$ for the tensor component when the associated permutation is understood; the full representation is defined in Section~\ref{sec:formal}.

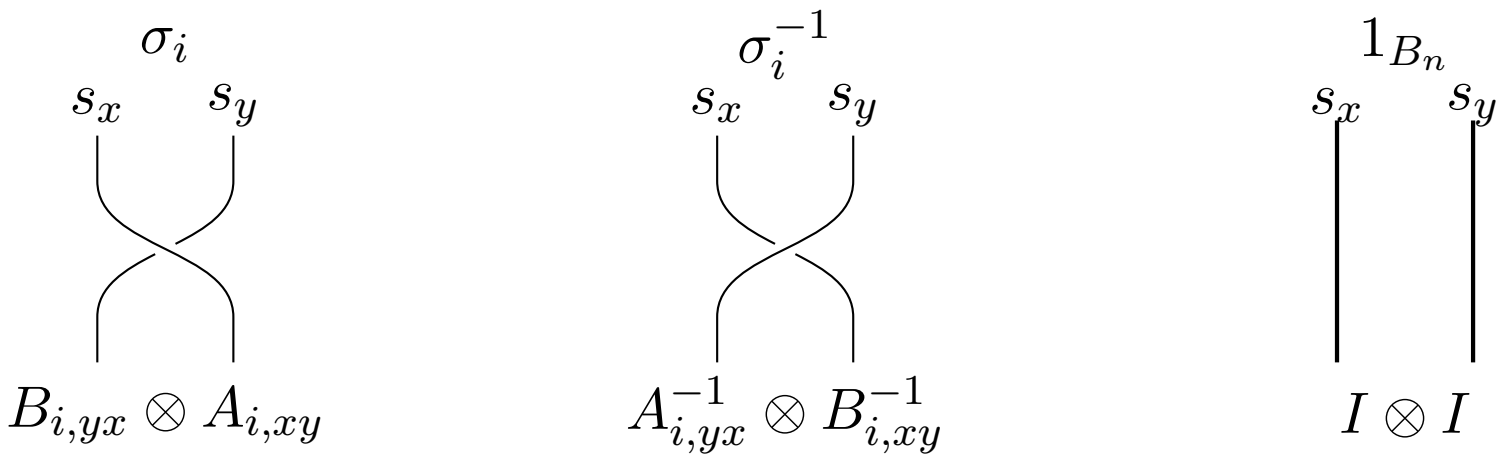
\begin{figure}[H]
\centering
\begin{tikzpicture}
\begin{scope}[xshift=0cm]
\pic[
  braid/number of strands=2,
  braid/width=.9cm,
  braid/height=1.0cm
] {braid={s_1^{-1}}};
\node at (0.45,2.1) {$\sigma_i$};
\node at (0,1.7) {$s_x$};
\node at (.9,1.7) {$s_y$};
\node at (.45,-0.35) {$B_{i,yx}\otimes A_{i,xy}$};
\end{scope}

\begin{scope}[xshift=4.1cm]
\pic[
  braid/number of strands=2,
  braid/width=.9cm,
  braid/height=1.0cm
] {braid={s_1}};
\node at (0.45,2.1) {$\sigma_i^{-1}$};
\node at (0,1.7) {$s_x$};
\node at (.9,1.7) {$s_y$};
\node at (.45,-0.35) {$A_{i,yx}^{-1}\otimes B_{i,xy}^{-1}$};
\end{scope}

\begin{scope}[xshift=8.2cm]
\draw[thick] (0,1.6) -- (0,0);
\draw[thick] (.9,1.6) -- (.9,0);
\node at (0.45,2.1) {$1_{B_n}$};
\node at (0,1.7) {$s_x$};
\node at (.9,1.7) {$s_y$};
\node at (.45,-0.35) {$\Id\otimes \Id$};
\end{scope}
\end{tikzpicture}
\caption{Local tensor assignments for a positive crossing, a negative crossing, and no crossing.}
\label{fig:local-tensors}
\end{figure}

For example, if the current local order is $(s_x,s_y)$, then a positive crossing $\sigma_i$ contributes, in the resulting local bottom order $(s_y,s_x)$,
\[
H(\sigma_i)=B_{i,yx}\otimes A_{i,xy};
\]
see Figure~\ref{fig:local-tensors}.

Similarly, a negative crossing $\sigma_i^{-1}$ contributes
\[
H(\sigma_i^{-1})=A_{i,yx}^{-1}\otimes B_{i,xy}^{-1}.
\]

For the identity braid \(1_{B_n}\), no strand receives a nontrivial token and the bottom order remains \((s_1,\ldots,s_n)\).  Hence the accumulated tensor contribution is (see Figure~\ref{fig:local-tensors})
\[
H(1_{B_n})=\Id^{\otimes n}.
\]

\subsection{Verifying braid relations}
We now verify the defining braid relations under the strand-tracking rules.  Inverse cancellation and far commutativity follow directly from the local construction.  The cubic relation is the only defining braid relation that requires additional algebraic relations among the three-index coefficients.

\subsection*{The cubic braid relation}

\begin{figure}[H]
\centering
\begin{tikzpicture}
\begin{scope}[xshift=0cm]
\pic[
  braid/number of strands=3,
  braid/width=.75cm,
  braid/height=.95cm
] {braid={s_1^{-1} s_2^{-1} s_1^{-1}}};
\node at (.8,3.8) {$\sigma_i\sigma_{i+1}\sigma_i$};
\node at (0,3.35) {$s_x$};
\node at (.75,3.35) {$s_y$};
\node at (1.5,3.35) {$s_z$};
\node[align=center] at (.8,-.6) {\footnotesize $\left(B_{i+1,zx}B_{i,zy}\right)\otimes$\\[-1mm]\footnotesize $\left(B_{i,yx}A_{i,yz}\right)\otimes$\\[-1mm]\footnotesize $\left(A_{i,xy}A_{i+1,xz}\right)$};
\end{scope}
\node at (3.4,1.5) {$=$};
\begin{scope}[xshift=4.6cm]
\pic[
  braid/number of strands=3,
  braid/width=.75cm,
  braid/height=.95cm
] {braid={s_2^{-1} s_1^{-1} s_2^{-1}}};
\node at (.8,3.8) {$\sigma_{i+1}\sigma_i\sigma_{i+1}$};
\node at (0,3.35) {$s_x$};
\node at (.75,3.35) {$s_y$};
\node at (1.5,3.35) {$s_z$};
\node[align=center] at (.8,-.6) {\footnotesize $\left(B_{i+1,zy}B_{i,zx}\right)\otimes$\\[-1mm]\footnotesize $\left(A_{i+1,yz}B_{i+1,yx}\right)\otimes$\\[-1mm]\footnotesize $\left(A_{i,xz}A_{i+1,xy}\right)$};
\end{scope}
\end{tikzpicture}
\caption{Cubic braid relation.  The equality follows from the exchange laws \eqref{eq:BB}, \eqref{eq:BA}, and \eqref{eq:AA}.}
\label{fig:cubic}
\end{figure}
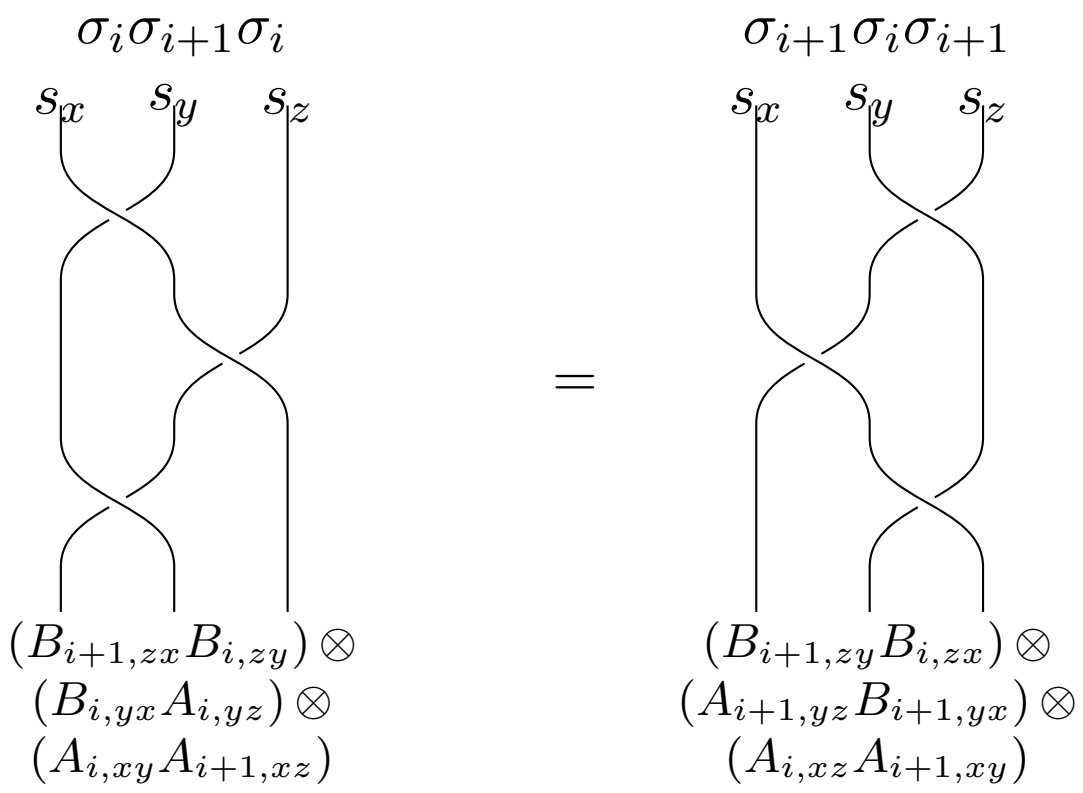

Recall from Remark~\ref{rem:AB-meaning}
that an \(A\)-token records an over-crossing event and a \(B\)-token records
an under-crossing event.  In the cubic relation three strands are involved,
and each of them meets the other two strands exactly once on each side of the cubic relation (see Figure \ref{fig:cubic})
\[
\sigma_i\sigma_{i+1}\sigma_i
=
\sigma_{i+1}\sigma_i\sigma_{i+1}.
\]
The two braid words have the same final local bottom order,
\[
(s_z,s_y,s_x),
\]
so the tensor factors must be compared strand by strand in this common
bottom order.

There are exactly three local comparisons to make.  The strand ending in the
first bottom position, namely \(s_z\), receives two \(B\)-tokens.  The two
sides give the same two interactions, but in the opposite symbolic order:
\[
B_{i+1,zx}B_{i,zy}
\qquad\text{and}\qquad
B_{i+1,zy}B_{i,zx}.
\]
The middle strand \(s_y\) receives
one \(B\)-token and one \(A\)-token.  The two sides give
\[
B_{i,yx}A_{i,yz}
\qquad\text{and}\qquad
A_{i+1,yz}B_{i+1,yx},
\]
Finally, the strand ending in
the third bottom position, namely \(s_x\), receives two \(A\)-tokens, giving
\[
A_{i,xy}A_{i+1,xz}
\qquad\text{and}\qquad
A_{i,xz}A_{i+1,xy}
\]
Thus the desired local tensor equality is

\[
B_{i+1,zx}B_{i,zy}\otimes B_{i,yx}A_{i,yz}\otimes A_{i,xy}A_{i+1,xz}= B_{i+1,zy}B_{i,zx}\otimes A_{i+1,yz}B_{i+1,yx}\otimes A_{i,xz}A_{i+1,xy}
\]

One convenient way to enforce this tensor equality factor by factor is to introduce nonzero scalars
\(\lambda_{BB},\lambda_{BA},\lambda_{AA}\in k^\times\), which may depend on the local data \(i,x,y,z\), such that
\[
B_{i+1,zx}B_{i,zy}
=
\lambda_{BB} B_{i+1,zy}B_{i,zx},
\]
\[
B_{i,yx}A_{i,yz}
=
\lambda_{BA} A_{i+1,yz}B_{i+1,yx},
\]
and
\[
A_{i,xy}A_{i+1,xz}
=
\lambda_{AA} A_{i,xz}A_{i+1,xy},
\]
with the compatibility condition
\[
\lambda_{BB}\lambda_{BA}\lambda_{AA}=1.
\]
This provides a sufficient factorwise scalar normalization of the local tensor equality; we do not claim that every solution of the tensor equality must arise in this form.  Throughout the paper we use the normalization
\[
\lambda_{BB}=-1,
\qquad
\lambda_{BA}=-1,
\qquad
\lambda_{AA}=1.
\]
Accordingly, we impose the following exchange relations for every
\[
1\leq i\leq n-2
\]
and every pairwise distinct triple
\[
x,y,z\in[n]:
\]
\begin{align}
A_{i,xy}A_{i+1,xz}
&=
A_{i,xz}A_{i+1,xy}, \label{eq:AA}\\
B_{i+1,zx}B_{i,zy}
&=
-B_{i+1,zy}B_{i,zx}, \label{eq:BB}\\
B_{i,yx}A_{i,yz}
&=
-A_{i+1,yz}B_{i+1,yx}. \label{eq:BA}
\end{align}
The assumption \(\operatorname{char}(k)\neq 2\) is needed so that the signs in \eqref{eq:BB} and \eqref{eq:BA} do not collapse.

The exchange laws \eqref{eq:AA}, \eqref{eq:BB}, and \eqref{eq:BA} impose precisely the three local exchanges used in the displayed verification of the cubic relation and do not add commutativity relations for unrelated symbols or distant Artin positions.  They are therefore sufficient for the cubic braid relation.  We do not claim uniqueness or minimality among all possible systems of relations; these are the relations used throughout the present construction.

\begin{theorem}\label{thm:informal-cubic}
The cubic braid relation
\[
\sigma_i\sigma_{i+1}\sigma_i=\sigma_{i+1}\sigma_i\sigma_{i+1}
\]
is respected by the accumulated tensor assignments.
\end{theorem}

\begin{proof}
Let the current local order in positions \(i,i+1,i+2\) be
\[
(s_x,s_y,s_z),
\]
where \(x,y,z\) are distinct.

For the left-hand side \(\sigma_i\sigma_{i+1}\sigma_i\), the final local order is
\[
(s_z,s_y,s_x),
\]
and the accumulated tensor is
\[ 
\left(B_{i+1,zx}B_{i,zy}\right)
\otimes
\left(B_{i,yx}A_{i,yz}\right)
\otimes
\left(A_{i,xy}A_{i+1,xz}\right).
\]
For the right-hand side \(\sigma_{i+1}\sigma_i\sigma_{i+1}\), the final local order is again
\[
(s_z,s_y,s_x),
\]
and the accumulated tensor is
\[
\left(B_{i+1,zy}B_{i,zx}\right)
\otimes
\left(A_{i+1,yz}B_{i+1,yx}\right)
\otimes
\left(A_{i,xz}A_{i+1,xy}\right).
\]
By \eqref{eq:BB},
\[
B_{i+1,zx}B_{i,zy}=-B_{i+1,zy}B_{i,zx}.
\]
By \eqref{eq:BA},
\[
B_{i,yx}A_{i,yz}=-A_{i+1,yz}B_{i+1,yx}.
\]
By \eqref{eq:AA},
\[
A_{i,xy}A_{i+1,xz}=A_{i,xz}A_{i+1,xy}.
\]
Thus two tensor factors acquire a minus sign, and their product is \(( -1)(-1)=+1\).  Hence the two accumulated tensors are equal.
\end{proof}

\subsection*{Inverse cancellation}

\begin{proposition}\label{prop:informal-inverse}
The relations
\[
\sigma_i\sigma_i^{-1}=1_{B_n},
\qquad
\sigma_i^{-1}\sigma_i=1_{B_n}
\]
are respected by the accumulated tensor assignments.
\end{proposition}

\begin{figure}[H]
\centering
\begin{tikzpicture}
\begin{scope}[xshift=0cm]
\pic[
  braid/number of strands=2,
  braid/width=.9cm,
  braid/height=1.0cm
] {braid={s_1 s_1^{-1}}};
\node at (0.45,3.1) {$\sigma_i\sigma_i^{-1}$};
\node at (0,2.7) {$s_x$};
\node at (.9,2.7) {$s_y$};
\node[align=center] at (.45,-0.35) {$A_{i,xy}A_{i,xy}^{-1}$\, $\otimes$\, $B_{i,yx}B_{i,yx}^{-1}$};
\end{scope}
\node at (3.2,1.2) {$=$};
\begin{scope}[xshift=4.2cm]
\pic[
  braid/number of strands=2,
  braid/width=.9cm,
  braid/height=1.0cm
] {braid={s_1^{-1} s_1}};
\node at (0.45,3.1) {$\sigma_i^{-1}\sigma_i$};
\node at (0,2.7) {$s_x$};
\node at (.9,2.7) {$s_y$};
\node[align=center] at (.45,-0.35) {$B_{i,xy}^{-1}B_{i,xy}$\, $\otimes$\, $A_{i,yx}^{-1}A_{i,yx}$};
\end{scope}
\node at (7.2,1.2) {$=$};
\begin{scope}[xshift=8.2cm]
\draw[thick] (0,2.55) -- (0,0);
\draw[thick] (.9,2.55) -- (.9,0);
\node at (0.45,3.1) {$1_{B_n}$};
\node at (0,2.7) {$s_x$};
\node at (.9,2.7) {$s_y$};
\node at (.45,-0.35) {$\Id\otimes \Id$};
\end{scope}
\end{tikzpicture}
\caption{Inverse cancellation for \(\sigma_i\sigma_i^{-1}=1_{B_n}\).}
\label{fig:inverse-cancellation}
\end{figure}
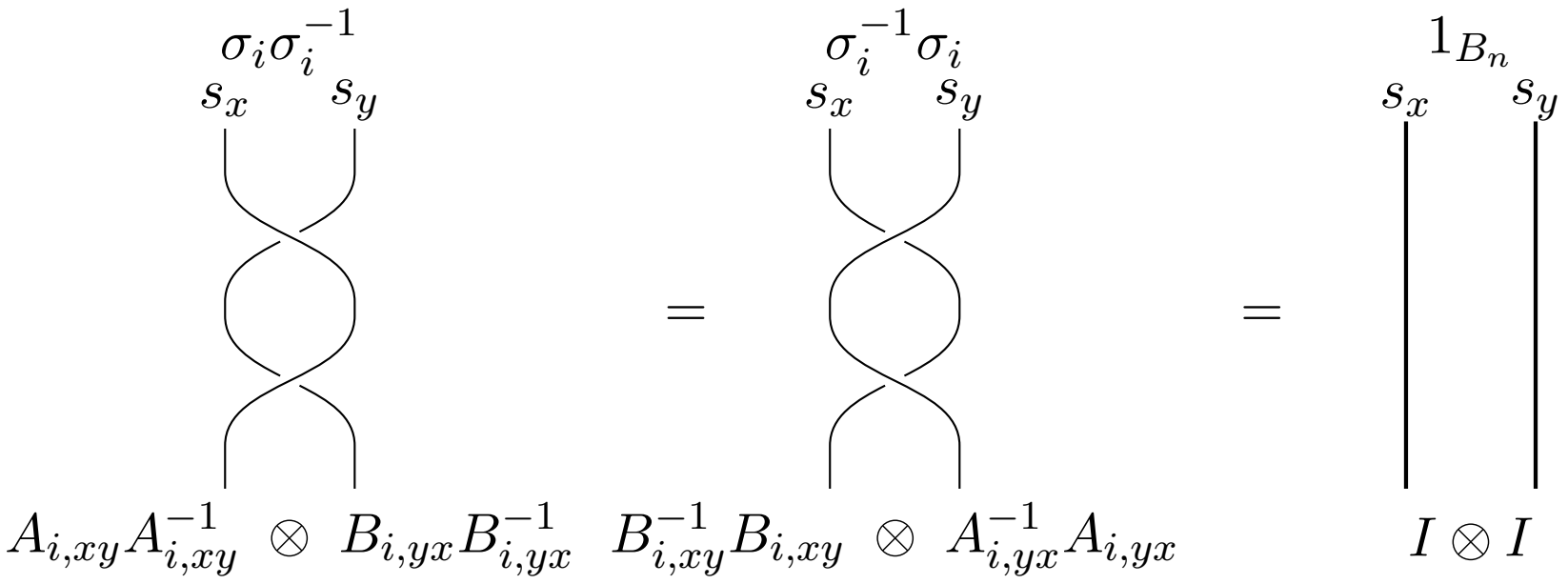

\begin{proof}
We check \(\sigma_i\sigma_i^{-1}\).  Let the current local order be \((s_x,s_y)\).  Applying \(\sigma_i\) assigns
\[
s_x:A_{i,xy},\qquad s_y:B_{i,yx},
\]
and changes the order to \((s_y,s_x)\).  Applying \(\sigma_i^{-1}\) to this new local order assigns
\[
s_x:A_{i,xy}^{-1},\qquad s_y:B_{i,yx}^{-1},
\]
and returns the order to \((s_x,s_y)\).  Hence
\[
T_x(\sigma_i\sigma_i^{-1})=A_{i,xy}A_{i,xy}^{-1}=\Id,
\]
and
\[
T_y(\sigma_i\sigma_i^{-1})=B_{i,yx}B_{i,yx}^{-1}=\Id.
\]
Therefore the local tensor is \(\Id\otimes \Id\) (see Figure \ref{fig:inverse-cancellation}).  The computation for \(\sigma_i^{-1}\sigma_i\) is the same, using the inverse relations in the opposite order.
\end{proof}

\subsection*{Far commutativity}

\begin{proposition}\label{prop:informal-far}
For \(|i-j|\geq 2\), the far commutativity relation
\[
\sigma_i\sigma_j=\sigma_j\sigma_i
\]
is respected by the accumulated tensor assignments.
\end{proposition}

\begin{figure}[H]
\centering
\begin{tikzpicture}
\begin{scope}[xshift=0cm]
\pic[
  braid/number of strands=4,
  braid/width=.65cm,
  braid/height=.95cm
] {braid={s_3^{-1} s_1^{-1}}};
\node at (1.0,3.0) {$\sigma_i\sigma_j$};
\node at (0,2.55) {$s_x$};
\node at (.65,2.55) {$s_y$};
\node at (1.3,2.55) {$s_u$};
\node at (1.95,2.55) {$s_v$};
\node[align=center] at (1.0,-.55) {\footnotesize $B_{i,yx}\otimes A_{i,xy}\otimes B_{j,vu}\otimes A_{j,uv}$};
\end{scope}
\node at (4.0,1.15) {$=$};
\begin{scope}[xshift=5.1cm]
\pic[
  braid/number of strands=4,
  braid/width=.65cm,
  braid/height=.95cm
] {braid={s_1^{-1} s_3^{-1}}};
\node at (1.0,3.0) {$\sigma_j\sigma_i$};
\node at (0,2.55) {$s_x$};
\node at (.65,2.55) {$s_y$};
\node at (1.3,2.55) {$s_u$};
\node at (1.95,2.55) {$s_v$};
\node[align=center] at (1.0,-.55) {\footnotesize $B_{i,yx}\otimes A_{i,xy}\otimes B_{j,vu}\otimes A_{j,uv}$};
\end{scope}
\end{tikzpicture}
\caption{Far commutativity.  Distant crossings affect disjoint pairs.}
\label{fig:far-commutativity}
\end{figure}
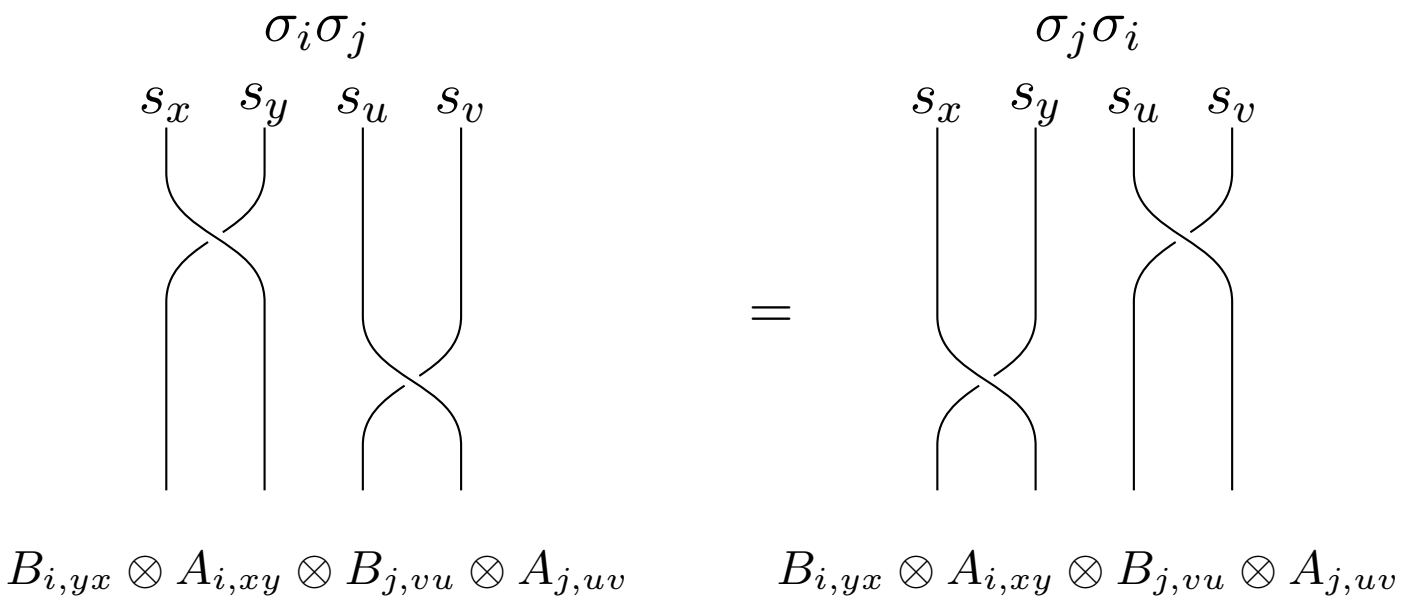

\begin{proof}
Assume \(i<j\) and \(|i-j|\geq 2\).  Since the affected positions are disjoint, suppose the relevant part of the current order is
\[
(\ldots,s_x,s_y,\ldots,s_u,s_v,\ldots),
\]
where \(s_x,s_y\) occupy positions \(i,i+1\), and \(s_u,s_v\) occupy positions \(j,j+1\).  Applying \(\sigma_i\) and \(\sigma_j\) in either order produces the same final local order
\[
(\ldots,s_y,s_x,\ldots,s_v,s_u,\ldots),
\]
and the same affected tensor factors
\[
\cdots\otimes B_{i,yx}\otimes A_{i,xy}\otimes\cdots\otimes B_{j,vu}\otimes A_{j,uv}\otimes\cdots .
\]
No exchange relation among the coefficients is required; see Figure~\ref{fig:far-commutativity}.
\end{proof}

\subsection*{Adjacent noncommutativity is not forced}

\begin{proposition}\label{prop:informal-noncomm}
For every \(1\leq i\leq n-2\),
\[
\sigma_i\sigma_{i+1}\neq\sigma_{i+1}\sigma_i.
\]
\end{proposition}

\begin{figure}[H]
\centering
\begin{tikzpicture}
\begin{scope}[xshift=0cm]
\pic[
  braid/number of strands=3,
  braid/width=.75cm,
  braid/height=.95cm
] {braid={s_2^{-1} s_1^{-1}}};
\node at (.75,3.0) {$\sigma_i\sigma_{i+1}$};
\node at (0,2.55) {$s_x$};
\node at (.75,2.55) {$s_y$};
\node at (1.5,2.55) {$s_z$};
\node[align=center] at (.75,-.55) {\footnotesize $B_{i,yx}\otimes B_{i+1,zx}\otimes A_{i,xy}A_{i+1,xz}$};
\end{scope}
\node at (3.35,1.1) {$\neq$};
\begin{scope}[xshift=4.55cm]
\pic[
  braid/number of strands=3,
  braid/width=.75cm,
  braid/height=.95cm
] {braid={s_1^{-1} s_2^{-1}}};
\node at (.75,3.0) {$\sigma_{i+1}\sigma_i$};
\node at (0,2.55) {$s_x$};
\node at (.75,2.55) {$s_y$};
\node at (1.5,2.55) {$s_z$};
\node[align=center] at (.75,-.55) {\footnotesize $B_{i+1,zy}B_{i,zx}\otimes A_{i,xz}\otimes A_{i+1,yz}$};
\end{scope}
\end{tikzpicture}
\caption{Adjacent products are not forced to commute.}
\label{fig:adjacent-noncomm}
\end{figure}
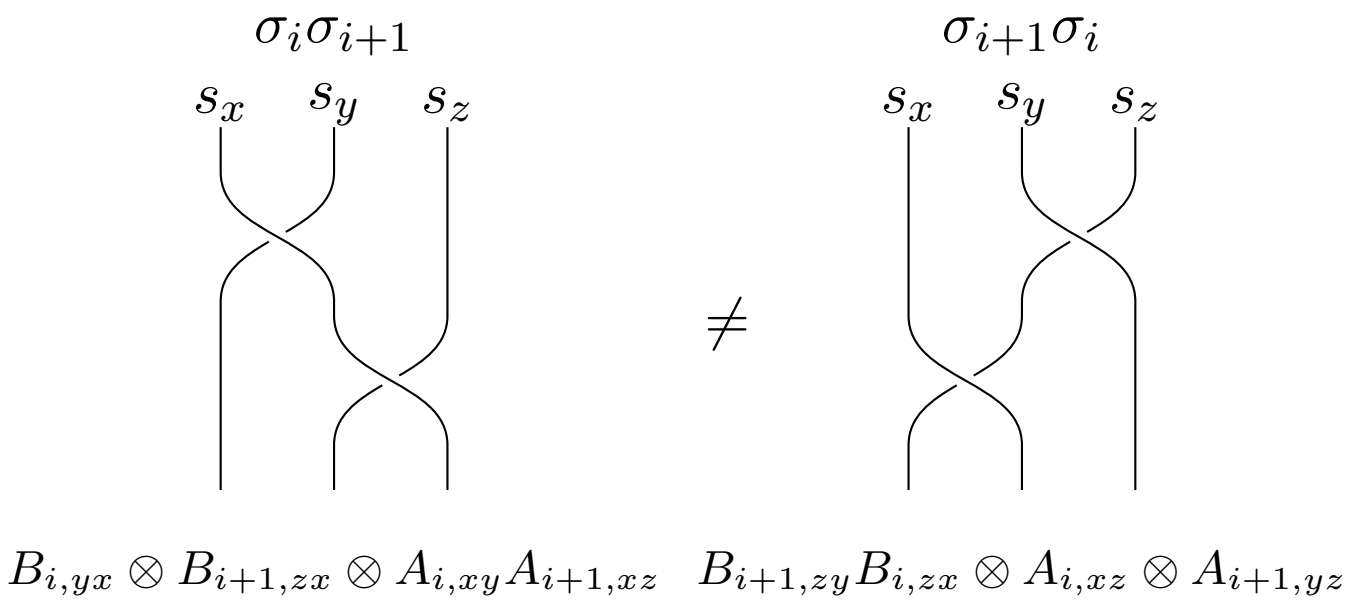

\begin{proof}
Let the current local order in positions \(i,i+1,i+2\) be
\[
(s_x,s_y,s_z),
\]
where \(x,y,z\) are distinct.  We first consider \(\sigma_i\sigma_{i+1}\).  Applying \(\sigma_i\) assigns
\[
s_x:A_{i,xy},\qquad s_y:B_{i,yx},
\]
and the local order becomes \((s_y,s_x,s_z)\).  Applying \(\sigma_{i+1}\) to the current pair \((s_x,s_z)\) assigns
\[
s_x:A_{i+1,xz},\qquad s_z:B_{i+1,zx}.
\]
The final local order is \((s_y,s_z,s_x)\), and the tensor is
\[
B_{i,yx}\otimes B_{i+1,zx}\otimes A_{i,xy}A_{i+1,xz}.
\]

Now consider \(\sigma_{i+1}\sigma_i\).  Applying \(\sigma_{i+1}\) first assigns
\[
s_y:A_{i+1,yz},\qquad s_z:B_{i+1,zy},
\]
and the local order becomes \((s_x,s_z,s_y)\).  Applying \(\sigma_i\) to \((s_x,s_z)\) assigns
\[
s_x:A_{i,xz},\qquad s_z:B_{i,zx}.
\]
The final local order is \((s_z,s_x,s_y)\), and the tensor is
\[
B_{i+1,zy}B_{i,zx}\otimes A_{i,xz}\otimes A_{i+1,yz}.
\]
The final local orders are different.  In particular, the associated permutations are different, so the strand-tracking construction does not identify the two adjacent products; see Figure~\ref{fig:adjacent-noncomm}.
\end{proof}

\section{Formal construction using the product \texorpdfstring{$\bullet$}{bullet}}\label{sec:formal}
We now formulate the strand-tracking construction algebraically.  The essential point is that the tensor produced by a braid word must be retained together with the permutation of strand labels determined by that word.

Let \(k\) be a field with \(\operatorname{char}(k)\neq 2\), fix \(n\geq2\), and set
\[
[n]=\{1,2,\ldots,n\}.
\]

\begin{definition}\label{def:Hn-subalgebra}
Let \(\HH\) be the associative unital \(k\)-algebra generated by formal invertible symbols
\[
A_{i,xy}^{\pm1},\qquad B_{i,xy}^{\pm1},
\qquad
1\leq i\leq n-1,\quad x,y\in[n],\quad x\neq y,
\]
subject to the inverse relations
\[
A_{i,xy}A_{i,xy}^{-1}=A_{i,xy}^{-1}A_{i,xy}=I,
\qquad
B_{i,xy}B_{i,xy}^{-1}=B_{i,xy}^{-1}B_{i,xy}=I,
\]
and, for every \(1\leq i\leq n-2\) and every pairwise distinct \(x,y,z\in[n]\), the exchange relations
\begin{align*}
A_{i,xy}A_{i+1,xz}&=A_{i,xz}A_{i+1,xy},\\
B_{i+1,zx}B_{i,zy}&=-B_{i+1,zy}B_{i,zx},\\
B_{i,yx}A_{i,yz}&=-A_{i+1,yz}B_{i+1,yx}.
\end{align*}
No additional relations are imposed in the definition of \(\HH\).
\end{definition}

Thus \(\HH\) is the universal coefficient algebra for the strand-tracking construction.  In particular, whenever invertible elements with the same names are chosen in an associative unital \(k\)-algebra \(\AAA\) and satisfy the displayed inverse and exchange relations, the assignment on generators extends uniquely to a unital \(k\)-algebra homomorphism from \(\HH\) into \(\AAA\). 

To see that $\HH$ is nonzero, consider the $k$-algebra with basis $u_a$, indexed by $a\in(\mathbb Z/2\mathbb Z)^{n+1}$ (with coordinates numbered $0,\ldots,n$), and multiplication
\[
u_a u_b=(-1)^{\sum_{r>s}a_r b_s}u_{a+b}.
\]
Bilinearity of the exponent modulo two gives associativity, and $u_0$ is the identity. Writing $e_j$ for the $j$-th coordinate vector, we have $u_{e_j}^2=u_0$ and $u_{e_j}u_{e_l}=-u_{e_l}u_{e_j}$ for $j\ne l$. The assignments $A_{i,xy}\mapsto u_{e_0}$ and $B_{i,xy}\mapsto u_{e_y}$ satisfy the three exchange laws and the inverse relations. Thus $\HH$ admits a unital homomorphism to a nonzero algebra.

Recall from Section~\ref{sec:preliminaries} that \(S_n\) is the symmetric group on \([n]\), that \(P_i\in S_n\) exchanges \(i\) and \(i+1\), and that for \(P,Q\in S_n\) we use the convention
\[
(PQ)(r)=P(Q(r)).
\]
Thus, when a product acts on a label \(r\), \(Q\) is applied first and then \(P\).

We use two different permutation operations on \(\HH^{\otimes n}\).  They should not be confused.

\subsection*{The position action}\label{subsec:position-action}
For a pure tensor
\[
X=X_1\otimes X_2\otimes\cdots\otimes X_n\in\HH^{\otimes n},
\]
define
\[
P\triangleright X
\coloneq
X_{P(1)}\otimes X_{P(2)}\otimes\cdots\otimes X_{P(n)},
\]
and extend linearly.  Thus \(P_i\triangleright X\) swaps the \(i\)-th and \((i+1)\)-st tensor factors.  For all \(X,Y\in\HH^{\otimes n}\),
\[
P\triangleright(XY)=(P\triangleright X)(P\triangleright Y).
\]
With the above convention for permutation products, the composition order for this position operation is reversed:
\[
P\triangleright(Q\triangleright X)=(QP)\triangleright X,
\]
or equivalently
\[
(PQ)\triangleright X=Q\triangleright(P\triangleright X).
\]

\subsection*{The label action}\label{subsec:label-action}
For a permutation \(P\) of \([n]\), define on the generators of \(\HH\)
\[
P\cdot A_{r,xy}=A_{r,P(x)P(y)},
\qquad
P\cdot B_{r,xy}=B_{r,P(x)P(y)},
\]
and on inverses by
\[
P\cdot A_{r,xy}^{-1}=A_{r,P(x)P(y)}^{-1},
\qquad
P\cdot B_{r,xy}^{-1}=B_{r,P(x)P(y)}^{-1}.
\]
Because a permutation preserves pairwise distinct labels, each defining inverse relation and each defining exchange relation of \(\HH\) is sent to another defining relation of the same type.  Therefore the assignment extends to a well-defined \(k\)-algebra automorphism of \(\HH\), whose inverse is the action of \(P^{-1}\).  We extend it factorwise to \(\HH^{\otimes n}\):
\[
P\cdot(X_1\otimes\cdots\otimes X_n)
=(P\cdot X_1)\otimes\cdots\otimes(P\cdot X_n).
\]
It satisfies
\[
P\cdot(XY)=(P\cdot X)(P\cdot Y),
\qquad
P\cdot(Q\cdot X)=(PQ)\cdot X.
\]
The position and label operations commute:
\[
P\triangleright(Q\cdot X)=Q\cdot(P\triangleright X),
\]
since one permutes tensor factors while the other relabels the indices inside each factor.

\subsection*{Definition and basic properties of the bullet product}\label{subsec:bullet-product}
The tensor alone does not contain all information required to multiply strand histories: its associated permutation must also be retained.  We therefore set
\[
\GG\coloneq (\HH^{\otimes n})^\times\times S_n,
\]
where \((\HH^{\otimes n})^\times\) denotes the group of units of the tensor product algebra.

\begin{definition}\label{def:bullet-product}
For \((X,P_X),(Y,P_Y)\in\GG\), define
\[
(X,P_X)\bullet(Y,P_Y)
\coloneq
\bigl((P_Y\triangleright X)(P_X\cdot Y),\;P_XP_Y\bigr).
\]
The multiplication inside the first component is the ordinary multiplication in \(\HH^{\otimes n}\).
\end{definition}

Whenever the associated permutations are already clear from the braid word or from the displayed bottom order, we continue to use the shorter notation
\[
X\bullet Y=(P_Y\triangleright X)(P_X\cdot Y)
\]
for the tensor component.  In formal statements, however, the permutation is part of the element of \(\GG\).  This convention preserves the strand-history formulas used in Section~\ref{sec:informal} and in the examples below.

\begin{remark}[Semidirect-product form]\label{rem:semidirect-product}
The product in Definition~\ref{def:bullet-product} can be written as an ordinary semidirect-product multiplication after a change of tensor coordinates.  Let
\[
U=(\HH^{\otimes n})^\times
\]
and, for $P\in S_n$, define
\[
\alpha_P(X)=P\cdot\bigl(P^{-1}\triangleright X\bigr),\qquad X\in U.
\]
Because the position and label operations commute, the maps $\alpha_P$ are automorphisms of $U$ and satisfy $\alpha_{PQ}=\alpha_P\alpha_Q$.  Hence $S_n$ acts on $U$ by $\alpha$.  The map
\[
\Phi:\GG\longrightarrow U\rtimes_{\alpha}S_n,
\qquad
\Phi(X,P)=\bigl(P^{-1}\triangleright X,P\bigr),
\]
is a group isomorphism.  Indeed, if $(X,P),(Y,Q)\in\GG$, then a direct use of the reversed composition rule for $\triangleright$ gives
\[
\Phi\bigl((X,P)\bullet(Y,Q)\bigr)
=\bigl((P^{-1}\triangleright X)\,\alpha_P(Q^{-1}\triangleright Y),PQ\bigr),
\]
which is the standard multiplication in $U\rtimes_{\alpha}S_n$.  Thus $(\GG,\bullet)$ is, up to this natural coordinate change, a semidirect product of the tensor-unit group by $S_n$.  The $\bullet$ notation is retained because it directly reflects the strand-tracking update rule.
\end{remark}

\begin{proposition}\label{prop:bullet-closed}
The product \(\bullet\) is closed on \(\GG\).
\end{proposition}

\begin{proof}
Each position operation and each label action is an algebra automorphism of \(\HH^{\otimes n}\), so both preserve units.  Hence, if \(X\) and \(Y\) are units, then \((P_Y\triangleright X)(P_X\cdot Y)\) is again a unit.  The second component \(P_XP_Y\) is a permutation, so the product lies in \(\GG\).
\end{proof}

\begin{proposition}\label{prop:bullet-identity}
The element
\[
(I^{\otimes n},\mathrm{id})
\]
is the identity for \(\bullet\).
\end{proposition}

\begin{proof}
For \((X,P_X)\in\GG\), every position operation and every label action fixes \(I^{\otimes n}\).  Hence
\begin{align*}
(I^{\otimes n},\mathrm{id})\bullet(X,P_X)
&=((P_X\triangleright I^{\otimes n})(\mathrm{id}\cdot X),P_X)\\
&=(X,P_X),
\end{align*}
while
\[
(X,P_X)\bullet(I^{\otimes n},\mathrm{id})=(X,P_X).
\]
\end{proof}

\begin{proposition}\label{prop:bullet-associative}
The product \(\bullet\) is associative on \(\GG\).  Moreover, every \((X,P)\in\GG\) has inverse
\[
(X,P)^{\bullet-1}
=
\left(P^{-1}\cdot\bigl(P^{-1}\triangleright X^{-1}\bigr),\;P^{-1}\right).
\]
Consequently \((\GG,\bullet)\) is a group.
\end{proposition}

\begin{proof}
Let \((X,P_X),(Y,P_Y),(Z,P_Z)\in\GG\).  The tensor component of
\(((X,P_X)\bullet(Y,P_Y))\bullet(Z,P_Z)\) is
\begin{align*}
&P_Z\triangleright\bigl((P_Y\triangleright X)(P_X\cdot Y)\bigr)
\;((P_XP_Y)\cdot Z)\\
&=((P_YP_Z)\triangleright X)
(P_Z\triangleright(P_X\cdot Y))
((P_XP_Y)\cdot Z),
\end{align*}
where the reversed composition rule for the position operation was used.  On the other hand, the tensor component of
\((X,P_X)\bullet((Y,P_Y)\bullet(Z,P_Z))\) is
\begin{align*}
&((P_YP_Z)\triangleright X)
\left(P_X\cdot\bigl((P_Z\triangleright Y)(P_Y\cdot Z)\bigr)\right)\\
&=((P_YP_Z)\triangleright X)
(P_Z\triangleright(P_X\cdot Y))
((P_XP_Y)\cdot Z),
\end{align*}
using commutation of the position and label operations and the composition law for the label action.  Thus the tensor components agree, and both permutation components are \(P_XP_YP_Z\).  Hence \(\bullet\) is associative.

Now put
\[
Y=P^{-1}\cdot(P^{-1}\triangleright X^{-1}).
\]
Then
\[
(X,P)\bullet(Y,P^{-1})=(I^{\otimes n},\mathrm{id}),
\]
because
\[
P\cdot Y=P^{-1}\triangleright X^{-1}.
\]
For the reverse product, commutation of the two operations and the reversed composition rule give
\[
P\triangleright(P^{-1}\triangleright X^{-1})=X^{-1},
\]
and therefore
\[
(Y,P^{-1})\bullet(X,P)=(I^{\otimes n},\mathrm{id}).
\]
This proves the inverse formula and the group assertion.
\end{proof}

\subsection{Images of generators and their inverses}\label{subsec:generator-images}
For \(1\leq i\leq n-1\), define
\[
H_i
\coloneq
I^{\otimes(i-1)}
\otimes B_{i,(i+1)i}
\otimes A_{i,i(i+1)}
\otimes I^{\otimes(n-i-1)},
\]
and associate to \(H_i\) the permutation \(P_i\).  We also define
\[
H_i^{-1}
\coloneq
I^{\otimes(i-1)}
\otimes A_{i,(i+1)i}^{-1}
\otimes B_{i,i(i+1)}^{-1}
\otimes I^{\otimes(n-i-1)},
\]
and associate to it the same permutation \(P_i\).  The notation \(H_i^{-1}\) is justified by Proposition~\ref{prop:formal-inverse}.

For readability, when only tensor components are displayed we write, as before,
\[
H_i\bullet H_j=(P_j\triangleright H_i)(P_i\cdot H_j),
\]
while the associated permutation is \(P_iP_j\).

\begin{proposition}\label{prop:formal-inverse}
In \((\GG,\bullet)\), the elements \((H_i,P_i)\) and \((H_i^{-1},P_i)\) are inverses:
\[
(H_i,P_i)\bullet(H_i^{-1},P_i)=(I^{\otimes n},\mathrm{id}),
\]
\[
(H_i^{-1},P_i)\bullet(H_i,P_i)=(I^{\otimes n},\mathrm{id}).
\]
\end{proposition}

\begin{proof}
For the first identity, the tensor component is
\[
(P_i\triangleright H_i)(P_i\cdot H_i^{-1}).
\]
Now
\[
P_i\triangleright H_i
=
I^{\otimes(i-1)}\otimes A_{i,i(i+1)}\otimes B_{i,(i+1)i}\otimes I^{\otimes(n-i-1)},
\]
and
\[
P_i\cdot H_i^{-1}
=
I^{\otimes(i-1)}\otimes A_{i,i(i+1)}^{-1}\otimes B_{i,(i+1)i}^{-1}\otimes I^{\otimes(n-i-1)}.
\]
Componentwise multiplication gives \(I^{\otimes n}\), and the permutation component is \(P_iP_i=\mathrm{id}\).

For the reverse product, the tensor component is
\[
(P_i\triangleright H_i^{-1})(P_i\cdot H_i),
\]
with
\[
P_i\triangleright H_i^{-1}
=
I^{\otimes(i-1)}\otimes B_{i,i(i+1)}^{-1}\otimes A_{i,(i+1)i}^{-1}\otimes I^{\otimes(n-i-1)},
\]
and
\[
P_i\cdot H_i
=
I^{\otimes(i-1)}\otimes B_{i,i(i+1)}\otimes A_{i,(i+1)i}\otimes I^{\otimes(n-i-1)}.
\]
Again the tensor component is \(I^{\otimes n}\) and the permutation component is the identity.
\end{proof}

\subsection{The representation}\label{subsec:formal-relations}

\begin{theorem}\label{thm:representation}
The assignment
\begin{align}\label{eq:representation-map}
H:\Bn&\longrightarrow \GG,\\
\sigma_i&\longmapsto(H_i,P_i),\nonumber\\
\sigma_i^{-1}&\longmapsto(H_i^{-1},P_i)\nonumber
\end{align}
extends uniquely to a group homomorphism \(H:\Bn\to(\GG,\bullet)\).
\end{theorem}

\begin{proof}
The target \((\GG,\bullet)\) is a group by Proposition~\ref{prop:bullet-associative}.  It remains to verify the defining relations of \(\Bn\).

The inverse relations are Proposition~\ref{prop:formal-inverse}.

Suppose \(|i-j|\geq2\).  Then \(P_iP_j=P_jP_i\).  In addition, \(P_j\triangleright H_i=H_i\), \(P_i\triangleright H_j=H_j\), \(P_i\cdot H_j=H_j\), and \(P_j\cdot H_i=H_i\).  Hence the tensor components satisfy
\[
H_i\bullet H_j=H_iH_j,
\qquad
H_j\bullet H_i=H_jH_i.
\]
The ordinary tensor products on the right are equal because the nontrivial factors occur in disjoint tensor positions.  Since the permutation components also agree, the far commutativity relation is respected.

For the cubic relation we compare the tensor components of
\[
(H_i,P_i)\bullet(H_{i+1},P_{i+1})\bullet(H_i,P_i)
\]
and
\[
(H_{i+1},P_{i+1})\bullet(H_i,P_i)\bullet(H_{i+1},P_{i+1}).
\]
The first multiplication gives
\[
H_i\bullet H_{i+1}
=(P_{i+1}\triangleright H_i)(P_i\cdot H_{i+1}),
\]
whose local tensor part in positions \(i,i+1,i+2\) is
\[
B_{i,(i+1)i}
\otimes B_{i+1,(i+2)i}
\otimes A_{i,i(i+1)}A_{i+1,i(i+2)}.
\]
Its associated permutation is \(P_iP_{i+1}\).  Multiplying by \(H_i\) once more gives the local tensor
\begin{align*}
&\left(B_{i+1,(i+2)i}B_{i,(i+2)(i+1)}\right)
\otimes
\left(B_{i,(i+1)i}A_{i,(i+1)(i+2)}\right)\\
&\hspace{35mm}\otimes
\left(A_{i,i(i+1)}A_{i+1,i(i+2)}\right).
\end{align*}

On the other side,
\[
H_{i+1}\bullet H_i
=(P_i\triangleright H_{i+1})(P_{i+1}\cdot H_i),
\]
with local tensor part
\[
B_{i+1,(i+2)(i+1)}B_{i,(i+2)i}
\otimes A_{i,i(i+2)}
\otimes A_{i+1,(i+1)(i+2)}.
\]
Its associated permutation is \(P_{i+1}P_i\).  Multiplying by \(H_{i+1}\) gives the local tensor
\begin{align*}
&\left(B_{i+1,(i+2)(i+1)}B_{i,(i+2)i}\right)
\otimes
\left(A_{i+1,(i+1)(i+2)}B_{i+1,(i+1)i}\right)\\
&\hspace{35mm}\otimes
\left(A_{i,i(i+2)}A_{i+1,i(i+1)}\right).
\end{align*}
By \eqref{eq:BB}, the first factors differ by a sign; by \eqref{eq:BA}, the second factors differ by a sign; and by \eqref{eq:AA}, the third factors agree.  The two minus signs cancel.  Therefore the tensor components agree.  The permutation components agree as well, since
\[
P_iP_{i+1}P_i=P_{i+1}P_iP_{i+1}.
\]
Thus the cubic braid relation is respected.  All defining relations of \(\Bn\) are therefore satisfied, so the assignment extends uniquely to a group homomorphism.
\end{proof}

\section{Examples}\label{sec:examples}

We compute the strand histories for several braid words, beginning with two-strand examples and then using the mixed exchange law to simplify three-strand examples. Throughout this section $H(\beta)$ denotes the tensor component; the permutation is determined by the indicated bottom order.

\begin{example}[Hopf link]\label{ex:hopf}
Let
\[
\beta_H=\sigma_1^2\in B_2.
\]
The closure of \(\beta_H\) is the Hopf link.  The successive strand orders are
\[
(s_1,s_2)\longrightarrow(s_2,s_1)\longrightarrow(s_1,s_2),
\]
so the final bottom order is again \((s_1,s_2)\).  The strand histories are
\[
T_1(\beta_H)=A_{1,12}B_{1,12},
\qquad
T_2(\beta_H)=B_{1,21}A_{1,21}.
\]
Hence
\[
H(\beta_H)
=
\bigl(A_{1,12}B_{1,12}\bigr)
\otimes
\bigl(B_{1,21}A_{1,21}\bigr).
\]
For \(n=2\) there are no triples of pairwise distinct strand labels, so the exchange relations \eqref{eq:AA}--\eqref{eq:BA} impose no further reduction on this expression.
\end{example}

\begin{example}[Trefoil knot]\label{ex:trefoil}
Let
\[
\beta_T=\sigma_1^3\in B_2.
\]
Its closure is the trefoil knot.  The successive strand orders are
\[
(s_1,s_2)
\longrightarrow(s_2,s_1)
\longrightarrow(s_1,s_2)
\longrightarrow(s_2,s_1).
\]
Thus the final bottom order is \((s_2,s_1)\).  The two strand histories are
\[
T_1(\beta_T)=A_{1,12}B_{1,12}A_{1,12},
\qquad
T_2(\beta_T)=B_{1,21}A_{1,21}B_{1,21}.
\]
Therefore
\[
H(\beta_T)
=
\bigl(B_{1,21}A_{1,21}B_{1,21}\bigr)
\otimes
\bigl(A_{1,12}B_{1,12}A_{1,12}\bigr),
\]
where the tensor factors are written in the final bottom order \((s_2,s_1)\).
\end{example}

\begin{example}[Figure-eight knot]\label{ex:figure-eight}
Consider the three-strand braid
\[
\beta_8=(\sigma_1\sigma_2^{-1})^2
=\sigma_1\sigma_2^{-1}\sigma_1\sigma_2^{-1}\in B_3,
\]
whose closure is the figure-eight knot.  The strand orders evolve as
\[
\begin{aligned}
(s_1,s_2,s_3)
&\longrightarrow(s_2,s_1,s_3)
\longrightarrow(s_2,s_3,s_1)\\
&\longrightarrow(s_3,s_2,s_1)
\longrightarrow(s_3,s_1,s_2).
\end{aligned}
\]
Hence the final bottom order is \((s_3,s_1,s_2)\).  Reading from top to bottom gives
\[
\begin{aligned}
T_1(\beta_8)&=A_{1,12}B_{2,13}^{-1}A_{2,12}^{-1},\\
T_2(\beta_8)&=B_{1,21}A_{1,23}B_{2,21}^{-1},\\
T_3(\beta_8)&=A_{2,31}^{-1}B_{1,32}.
\end{aligned}
\]
These expressions simplify using the mixed exchange relation \eqref{eq:BA}.  With \((y,x,z)=(1,3,2)\),
\[
B_{1,13}A_{1,12}=-A_{2,12}B_{2,13},
\]
which is equivalently
\[
A_{1,12}B_{2,13}^{-1}=-B_{1,13}^{-1}A_{2,12}.
\]
Thus
\[
T_1(\beta_8)=-B_{1,13}^{-1}.
\]
Similarly, with \((y,x,z)=(2,1,3)\),
\[
B_{1,21}A_{1,23}=-A_{2,23}B_{2,21},
\]
so
\[
T_2(\beta_8)=-A_{2,23}.
\]
Finally, with \((y,x,z)=(3,2,1)\),
\[
B_{1,32}A_{1,31}=-A_{2,31}B_{2,32},
\]
and hence
\[
A_{2,31}^{-1}B_{1,32}=-B_{2,32}A_{1,31}^{-1}.
\]
Therefore
\[
T_3(\beta_8)=-B_{2,32}A_{1,31}^{-1}.
\]
Writing the tensor factors in final bottom order, we obtain
\[
\boxed{
H(\beta_8)
=-\bigl(B_{2,32}A_{1,31}^{-1}\bigr)
\otimes B_{1,13}^{-1}
\otimes A_{2,23}.
}
\]
\end{example}

\begin{example}[Whitehead link]\label{ex:whitehead}
Let
\[
\beta_W=\sigma_1\sigma_2^{-1}\sigma_1\sigma_2^{-2}\in B_3,
\]
whose closure is the Whitehead link.  The successive strand orders are
\[
\begin{aligned}
(s_1,s_2,s_3)
&\longrightarrow(s_2,s_1,s_3)
\longrightarrow(s_2,s_3,s_1)
\longrightarrow(s_3,s_2,s_1)\\
&\longrightarrow(s_3,s_1,s_2)
\longrightarrow(s_3,s_2,s_1).
\end{aligned}
\]
Thus the final bottom order is \((s_3,s_2,s_1)\).  The accumulated histories before using the exchange relations are
\[
\begin{aligned}
T_1(\beta_W)
&=A_{1,12}B_{2,13}^{-1}A_{2,12}^{-1}B_{2,12}^{-1},\\
T_2(\beta_W)
&=B_{1,21}A_{1,23}B_{2,21}^{-1}A_{2,21}^{-1},\\
T_3(\beta_W)
&=A_{2,31}^{-1}B_{1,32}.
\end{aligned}
\]
Using the same three instances of the mixed relation as in Example~\ref{ex:figure-eight}, followed by adjacent inverse cancellation, gives
\[
\begin{aligned}
T_1(\beta_W)&=-B_{1,13}^{-1}B_{2,12}^{-1},\\
T_2(\beta_W)&=-A_{2,23}A_{2,21}^{-1},\\
T_3(\beta_W)&=-B_{2,32}A_{1,31}^{-1}.
\end{aligned}
\]
Consequently,
\[
\boxed{
H(\beta_W)
=-\bigl(B_{2,32}A_{1,31}^{-1}\bigr)
\otimes\bigl(A_{2,23}A_{2,21}^{-1}\bigr)
\otimes\bigl(B_{1,13}^{-1}B_{2,12}^{-1}\bigr).
}
\]
The final tensor order \((s_3,s_2,s_1)\) reflects the permutation determined by the braid, while the three factors retain the separate interaction histories of the strands ending in those positions.
\end{example}

\begin{example}[$\sigma_1\sigma_2^{-1}\sigma_1$ vs. $\sigma_2\sigma_1^{-1}\sigma_2$] \label{subsec:K3-example}

Let
\[
\Sigma_1=\sigma_1\sigma_2^{-1}\sigma_1,
\qquad
\Sigma_2=\sigma_2\sigma_1^{-1}\sigma_2.
\]
Both words have final bottom order
\[
(s_3,s_2,s_1).
\]

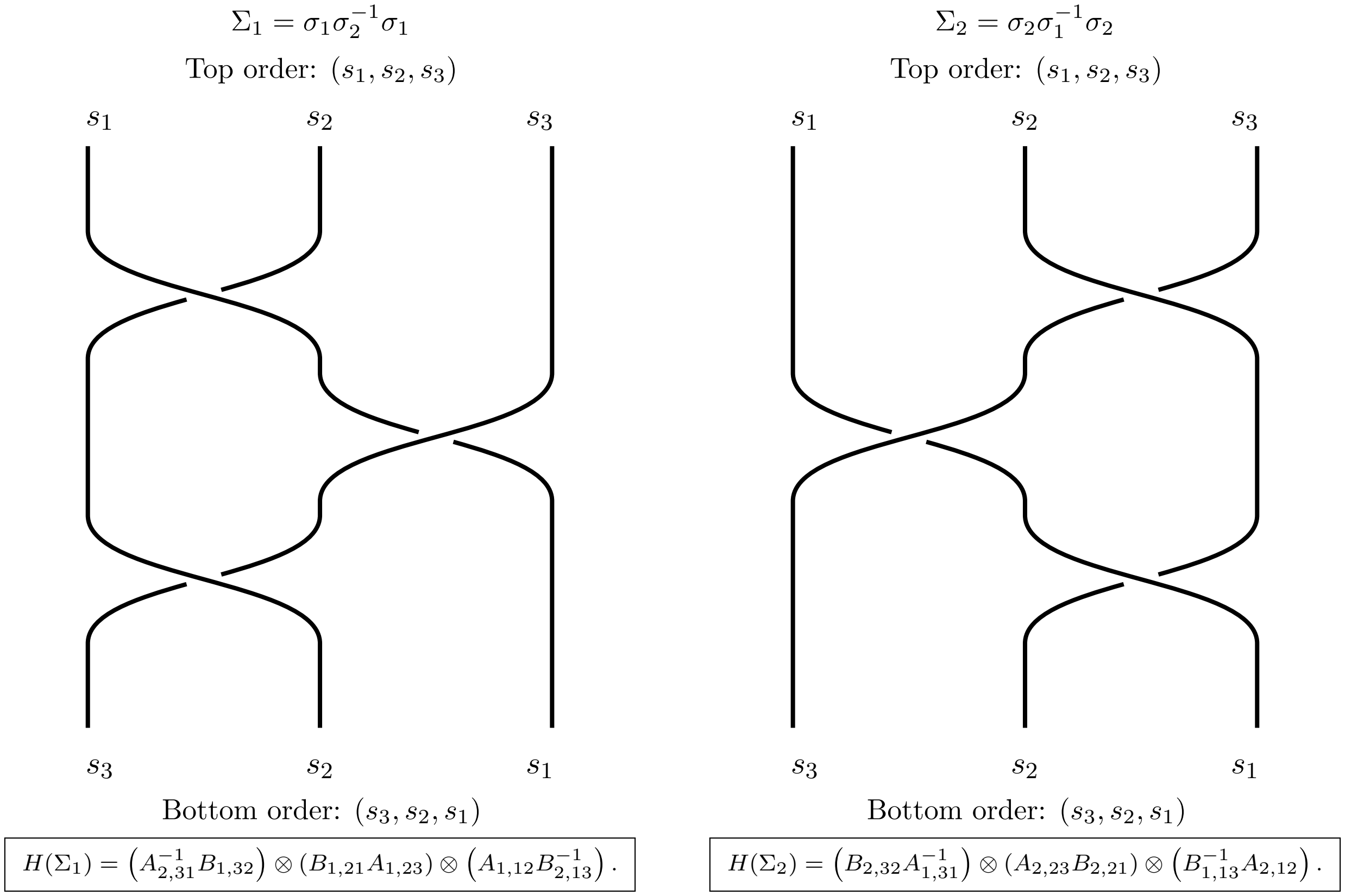
\begin{figure}[H]
\centering
\begin{minipage}[t]{0.48\textwidth}
\centering
{\small $\Sigma_1=\sigma_1\sigma_2^{-1}\sigma_1$}\par\vspace{1mm}
{\small Top order: $(s_1,s_2,s_3)$}\par\vspace{1mm}
\begin{tabular*}{0.72\linewidth}{@{\extracolsep{\fill}}ccc@{}}
$s_1$ & $s_2$ & $s_3$
\end{tabular*}\par\vspace{0.5mm}
\resizebox{0.72\textwidth}{!}{%
\begin{tikzpicture}
\pic[
  braid/number of strands=3,
  braid/width=.75cm,
  braid/height=.46cm
] {braid={s_1^{-1} s_2 s_1^{-1}}};
\end{tikzpicture}}
\par\vspace{0.5mm}
\begin{tabular*}{0.72\linewidth}{@{\extracolsep{\fill}}ccc@{}}
$s_3$ & $s_2$ & $s_1$
\end{tabular*}\par\vspace{0.8mm}
{\small Bottom order: $(s_3,s_2,s_1)$}\par\vspace{1mm}
\fbox{\parbox{0.94\linewidth}{\centering\scriptsize
$H(\Sigma_1)=
\left(A_{2,31}^{-1}B_{1,32}\right)
\otimes
\left(B_{1,21}A_{1,23}\right)
\otimes
\left(A_{1,12}B_{2,13}^{-1}\right).$}}
\end{minipage}
\hfill
\begin{minipage}[t]{0.48\textwidth}
\centering
{\small $\Sigma_2=\sigma_2\sigma_1^{-1}\sigma_2$}\par\vspace{1mm}
{\small Top order: $(s_1,s_2,s_3)$}\par\vspace{1mm}
\begin{tabular*}{0.72\linewidth}{@{\extracolsep{\fill}}ccc@{}}
$s_1$ & $s_2$ & $s_3$
\end{tabular*}\par\vspace{0.5mm}
\resizebox{0.72\textwidth}{!}{%
\begin{tikzpicture}
\pic[
  braid/number of strands=3,
  braid/width=.75cm,
  braid/height=.46cm
] {braid={s_2^{-1} s_1 s_2^{-1}}};
\end{tikzpicture}}
\par\vspace{0.5mm}
\begin{tabular*}{0.72\linewidth}{@{\extracolsep{\fill}}ccc@{}}
$s_3$ & $s_2$ & $s_1$
\end{tabular*}\par\vspace{0.8mm}
{\small Bottom order: $(s_3,s_2,s_1)$}\par\vspace{1mm}
\fbox{\parbox{0.94\linewidth}{\centering\scriptsize
$H(\Sigma_2)=
\left(B_{2,32}A_{1,31}^{-1}\right)
\otimes
\left(A_{2,23}B_{2,21}\right)
\otimes
\left(B_{1,13}^{-1}A_{2,12}\right).$}}
\end{minipage}
\caption{Diagrams with explicit strand labels at the endpoints and the final accumulated tensors for $\Sigma_1$ and $\Sigma_2$.}
\label{fig:K3}
\end{figure}

For $\Sigma_1$ the bottom order is $(s_3,s_2,s_1)$.  Reading from top to
bottom, the accumulated tokens are
\[
T_3(\Sigma_1)=A_{2,31}^{-1}B_{1,32},
\qquad
T_2(\Sigma_1)=B_{1,21}A_{1,23},
\qquad
T_1(\Sigma_1)=A_{1,12}B_{2,13}^{-1}.
\]
Therefore
\[
H(\Sigma_1)=
\left(A_{2,31}^{-1}B_{1,32}\right)
\otimes
\left(B_{1,21}A_{1,23}\right)
\otimes
\left(A_{1,12}B_{2,13}^{-1}\right).
\]

For $\Sigma_2$ the bottom order is also $(s_3,s_2,s_1)$.  The accumulated
tokens are
\[
T_3(\Sigma_2)=B_{2,32}A_{1,31}^{-1},
\qquad
T_2(\Sigma_2)=A_{2,23}B_{2,21},
\qquad
T_1(\Sigma_2)=B_{1,13}^{-1}A_{2,12}.
\]
Thus
\[
H(\Sigma_2)=
\left(B_{2,32}A_{1,31}^{-1}\right)
\otimes
\left(A_{2,23}B_{2,21}\right)
\otimes
\left(B_{1,13}^{-1}A_{2,12}\right).
\]

The three tensor factors in $H(\Sigma_1)$ can be compared with those in
$H(\Sigma_2)$ using the mixed exchange law \eqref{eq:BA}.  First, from
\[
B_{1,32}A_{1,31}=-A_{2,31}B_{2,32},
\]
we multiply on the left by $A_{2,31}^{-1}$ and on the right by
$A_{1,31}^{-1}$ to obtain
\[
A_{2,31}^{-1}B_{1,32}=-B_{2,32}A_{1,31}^{-1}.
\]
Second, directly from \eqref{eq:BA},
\[
B_{1,21}A_{1,23}=-A_{2,23}B_{2,21}.
\]
Third, from
\[
B_{1,13}A_{1,12}=-A_{2,12}B_{2,13},
\]
we multiply on the left by $B_{1,13}^{-1}$ and on the right by
$B_{2,13}^{-1}$ to obtain
\[
A_{1,12}B_{2,13}^{-1}=-B_{1,13}^{-1}A_{2,12}.
\]
Hence each tensor factor of $H(\Sigma_1)$ is the negative of the corresponding
tensor factor of $H(\Sigma_2)$.  Consequently,
\[
H(\Sigma_1)=(-1)^3H(\Sigma_2)=-H(\Sigma_2).
\]
    
\end{example}

\begin{example}[Borromean rings] \label{subsec:K4-example}

Let
\[
\Sigma=(\sigma_1^{-1}\sigma_2)^3
=\sigma_1^{-1}\sigma_2\sigma_1^{-1}\sigma_2\sigma_1^{-1}\sigma_2.
\]

\begin{figure}[H]
\centering
{\small $\Sigma=(\sigma_1^{-1}\sigma_2)^3=\sigma_1^{-1}\sigma_2\sigma_1^{-1}\sigma_2\sigma_1^{-1}\sigma_2$}\par\vspace{1mm}
{\small Top order: $(s_1,s_2,s_3)$}\par\vspace{1mm}
\begin{tabular*}{0.36\textwidth}{@{\extracolsep{\fill}}ccc@{}}
$s_1$ & $s_2$ & $s_3$
\end{tabular*}\par\vspace{0.5mm}
\resizebox{0.36\textwidth}{!}{%
\begin{tikzpicture}
\pic[
  braid/number of strands=3,
  braid/width=.75cm,
  braid/height=.36cm
] {braid={s_1 s_2^{-1} s_1 s_2^{-1} s_1 s_2^{-1}}};
\end{tikzpicture}}
\par\vspace{0.5mm}
\begin{tabular*}{0.36\textwidth}{@{\extracolsep{\fill}}ccc@{}}
$s_1$ & $s_2$ & $s_3$
\end{tabular*}\par\vspace{0.8mm}
{\small Bottom order: $(s_1,s_2,s_3)$}\par\vspace{1mm}
\fbox{\parbox{0.84\textwidth}{\centering\footnotesize
$H(\Sigma)=(-I)\otimes(-I)\otimes(-I)=-I\otimes I\otimes I.$}}
\caption{Diagram with explicit strand labels at the endpoints and the final accumulated tensor for $\Sigma$.}
\label{fig:K4}
\end{figure}

The sequence of bottom orders is
\[
\begin{aligned}
(s_1,s_2,s_3)
&\to(s_2,s_1,s_3)
\to(s_2,s_3,s_1)
\to(s_3,s_2,s_1)\\
&\to(s_3,s_1,s_2)
\to(s_1,s_3,s_2)
\to(s_1,s_2,s_3).
\end{aligned}
\]
Thus the final bottom order agrees with the initial order.  The accumulated tokens before using
any exchange law are
\[
\begin{aligned}
T_1(\Sigma)={}&B_{1,12}^{-1}A_{2,13}B_{2,12}A_{1,13}^{-1},\\
T_2(\Sigma)={}&A_{1,21}^{-1}B_{1,23}^{-1}A_{2,21}B_{2,23},\\
T_3(\Sigma)={}&B_{2,31}A_{1,32}^{-1}B_{1,31}^{-1}A_{2,32}.
\end{aligned}
\]
We now simplify them one by one.  From \eqref{eq:BA} with $i=1$, $y=1$,
$x=2$, and $z=3$, we have
\[
B_{1,12}A_{1,13}=-A_{2,13}B_{2,12}.
\]
Equivalently,
\[
A_{2,13}B_{2,12}=-B_{1,12}A_{1,13}.
\]
Thus
\[
\begin{aligned}
T_1(\Sigma)
&=B_{1,12}^{-1}\left(A_{2,13}B_{2,12}\right)A_{1,13}^{-1}\\
&=B_{1,12}^{-1}\left(-B_{1,12}A_{1,13}\right)A_{1,13}^{-1}\\
&=-I.
\end{aligned}
\]
Next, applying \eqref{eq:BA} with $i=1$, $y=2$, $x=3$, and $z=1$ gives
\[
B_{1,23}A_{1,21}=-A_{2,21}B_{2,23},
\]
and hence
\[
A_{2,21}B_{2,23}=-B_{1,23}A_{1,21}.
\]
Therefore
\[
\begin{aligned}
T_2(\Sigma)
&=A_{1,21}^{-1}B_{1,23}^{-1}\left(A_{2,21}B_{2,23}\right)\\
&=A_{1,21}^{-1}B_{1,23}^{-1}\left(-B_{1,23}A_{1,21}\right)\\
&=-I.
\end{aligned}
\]
Finally, from \eqref{eq:BA} with $i=1$, $y=3$, $x=1$, and $z=2$, we have
\[
B_{1,31}A_{1,32}=-A_{2,32}B_{2,31}.
\]
Taking inverses gives
\[
A_{1,32}^{-1}B_{1,31}^{-1}=-B_{2,31}^{-1}A_{2,32}^{-1}.
\]
Thus
\[
\begin{aligned}
T_3(\Sigma)
&=B_{2,31}\left(A_{1,32}^{-1}B_{1,31}^{-1}\right)A_{2,32}\\
&=B_{2,31}\left(-B_{2,31}^{-1}A_{2,32}^{-1}\right)A_{2,32}\\
&=-I.
\end{aligned}
\]
Consequently,
\[
H(\Sigma)=(-I)\otimes(-I)\otimes(-I)=-I\otimes I\otimes I.
\]
\end{example}

\begin{remark}
The Borromean rings in Example~\ref{subsec:K4-example} have zero pairwise linking numbers, yet the corresponding pure braid has a nontrivial sign in its image. This suggests that the image of a pure braid under $H$ may be described by its pairwise linking numbers together with an additional sign. We shall investigate this description and the corresponding structure of the kernel in a sequel to the present work.
\end{remark}

\section{Conclusion}\label{sec:conclusion}

We have constructed a strand-tracking representation of $B_n$ based on three-index noncommutative coefficients. The three exchange laws suffice for the cubic braid relation, and the tensor--permutation product gives a homomorphism $H:B_n\to\mathcal G_n$. The examples show how the separate strand histories can be computed and simplified using these laws. In particular, the two words in Example~\ref{subsec:K3-example} have the same final permutation but their tensor components differ by a sign.

The examples, particularly Example~\ref{subsec:K4-example}, also point to an interesting structure of the image and kernel of $H$. A systematic study of the role of pairwise linking numbers and the signs arising from the exchange laws will be undertaken in a sequel to this manuscript.

\section*{Tool Use}
During the preparation of this manuscript, ChatGPT (OpenAI) was used to assist with language editing, literature searches and mathematical verification of examples. The manuscript and braid diagrams were prepared using \LaTeX{} and TikZ, with AI assistance. The author reviewed and revised the AI-assisted output and takes full responsibility for the mathematical content and final manuscript.

\end{document}